\documentclass[11pt]{article}
\usepackage{}
\usepackage{amssymb}
\usepackage{amsmath}
\usepackage{amsthm}
\usepackage{amsfonts}
\usepackage{mathrsfs}
\newtheorem{thm}{Theorem}[section]

\newtheorem{lem}{Lemma}[section]
\newtheorem{rem}{Remark}[section]

\newtheorem{defn}{Definition}[section]
\newtheorem{exm}{Example}[section]
\newtheorem{ass}{Assumption}[section]
\newtheorem{con}{Condition}[section]

\numberwithin{equation}{section} \allowdisplaybreaks[4]
\begin{document}
\date{}
\pagestyle{plain}
\title{ Finite-horizon zero-sum continuous-time Markov games with one-side stopping and unbounded rates}
 \author{Xin Guo$^a$ and Zewu Zheng$^b$
	\thanks{X. Guo's email:  guox87@mail.sysu.edu.cn; Corresponding author (Z.W. Zheng)'s email: zhengzw@link.cuhk.edu.hk}  \\
	$^a$School of Science,  Sun Yat-Sen University, P.R. China\\
	$^b$Department of Statistics, the Chinese University of HongKong, P.R. China}

 \maketitle \underline{}

{\bf Abstract}  This paper studies a two-person zero-sum continuous-time Markov game with unbounded transition/reward rates  and finite horizon. The players can take their control actions, an additional feature here is  that only one of the players can choose a stopping time with constrained costs. First, by choosing the suitable terminal payoffs, we introduce  a system of continuous-time finite-horizon Markov games. Second, using the value of the games in the system and  the constrained costs, we piecewise construct a sequence of functions, and prove the existence of  the limit of the sequence. Third, by analyzing the properties of the limit and using the extension of Dynkin's formula, we not only prove  the existence of the value and a Nash equilibrium for the game, but also show that the value equals to the limit. Finally, we illustrate our results with an example.

\vspace{0.3cm}

\vspace{0.3cm}

 \setlength{\baselineskip}{0.25in}

\section{Introduction}

 In this paper we consider (two-person) zero-sum stochastic games, which have formed an important class of stochastic games with applications in many areas including queuing systems, telecommunication systems, mathematical finance, etc. According to the stopping time and control policies, the existing  zero-sum stochastic games can be roughly classified into three groups: 1) zero-sum stochastic games {\it with only control policies} \cite{BG-2014,  CG-23,GGPP23, GPS-22,GZ-17,XO05,  HLG-19,JN-2006,LS92, ML-2008,WC:2022}, in which the two players in the games can affect the state processes of the games by choosing control policies; 2) zero-sum stochastic games {\it with only stopping}, in which a  control policy of the games is a pair of stopping and any  policy can not affect the behavior of state process of the games \cite{Dy65,HM-14,Kit95,RS-01,SS-06}. Such games {\it with only stopping}  are the well-known Dynkin games, representing an adaptation of the optimal stopping dilemma, where two players monitor a Markov chain with the option to terminate its progression; and 3) zero-sum games {\it with both stopping and control policies}, in which the players can not only affect the state processes of the games by choosing  policies, but also randomly stop the games with constrained costs  \cite{GM07,PS-20}. Obviously, the third group of stochastic games \cite{CR-21,LCM-22,CCC-24,M-21,TC-24} is the combination of the former two groups. It should be mentioned that all the literatures \cite{CCC-24,CR-21,GM07,LCM-22,M-21,PS-20,TC-24}  on stochastic games with both stopping and control are on the infinite horizon models and for the  existence of values and  Nash equilibria.

  In this paper, we will study  another variety of stochastic games, and  focus on the case of {\it finite horizon} and continuous-time. Precisely, we will consider  a (two-person) zero-sum continuous-time Markov game with any given duration, in which  the two players  can both affect the state processes of the game by choosing  policies. In the meanwhile,  only one player can stop the game with constrained  costs. Such games have been called {\it Markov games with one-side stopping} in \cite{A-24}, and the existence of the value and a Nash equilbrium is ensured in  \cite{A-24}  for the case of finite states and actions. However, in reality, there are many situations such as the controlled queuing systems and birth-death processes with denumerable states, in which the state space may be infinite and the transition/reward rates  may be unbounded  \cite{BG-2014,GZ-19,HLG-19,JN-2006}. Therefore,  it is desirable  for practical applications to
study the  models with denumerable states and  unbounded rates.

 For the zero-sum continuous-time Markov games with one-side stopping, we extend the main results  in \cite{A-24} for finite states to a more general case that the state space is denumerable and reward/transition rates are allowed to be unbounded. The main contributions in this paper are as follows. First, by partitioning the given finite horizon and choosing suitable terminal payoffs, we introduce  a system of continuous-times zero-sum Markov games with finite-horizon; see (\ref{3.4}). Second, using the values of the games in the system as well as the constrained costs, we piecewise construct a sequence of functions in (\ref{3.5}). By the different arguments with those  in \cite{A-24}, we obtain some properties of the values and the sequence; see Lemmas \ref{Le-3.3}-\ref{Le-3.6} below. Third, Using the properties of the sequence, we  prove the existence of  the limit of the sequence, and further find some characterizations of the limit; see Theorem \ref{Th-4.1} below, which is the extension of Theorem 1 in \cite{A-24}. Forth, using the characterizations of the limit and the extension of Dynkin's formula, we not only prove  the existence of the value and  Nash equilibria for the game with one-side stopping and unbounded rates, but also show that the value equals to the limit;  see Theorem \ref{Th-4.2} below, which is the extension of Theorem 2 in \cite{A-24}. Finally, we show the difference between our results and those in \cite{A-24} with an example.

The rest of this paper is organized as follows.  In Section 2  we state the game model, and  give some preliminary facts in Section 3. Our results on the existence of the value and Nash equilibria of the game is given in Section 4. To illustrate our results, we give an example in Section 5.

\section{The game model}

{\bf Notation.} If ${\rm X}$ is Borel, we denote by ${\cal{B}}({\rm X})$ its Borel $\sigma$--algebra,  and by ${\rm P}({\rm X})$ the set of probability measures on ${\cal{B}}({\rm X})$ endowed with the topology of weak convergence.

 In this section we introduce the following model of a continuous-time two-person zero-sum stochastic game with both control and stopping:
\begin{eqnarray}
 \{ S, (A(i)\subset A, B(i)\subset B, i\in S), q(\cdot|t,i,a,b), r(t,i,a,b), g(t,i) \}, \label{2.1}
\end{eqnarray}
where $S$ is a denumerable {\it state space}; $A(i)$ and $B(i)$ are the sets of feasible controls in state $i$  of player 1 and player 2, $A$ and $B$ are their  control spaces, respectively. They  are assumed to be Borel spaces.   Let
\begin{eqnarray}
 \mathbb{K}:=\{(i,a,b)| i\in S, a\in A(i), b\in B(i) \}. \label{2.2}
 \end{eqnarray}
The element $q(\cdot|t,i,a,b)$ in (\ref{2.1}) is a {\it transition
 rate},  and so it has the following properties:
\begin{description}
\item[$\bullet$]  For each fixed $(i,a,b)\in \mathbb{K},t\geq 0 $, $q(\cdot|t,i,a,b)$ is a signed measure on $S$, whereas for any given $j\in S$, $q(j|\cdot)$ is a real-valued Borel measurable function on $[0,\infty)\times\mathbb{K}$;
\item[$\bullet$]  $0\leq q(j|t,i,a,b)<\infty$ for all $t\geq 0,(i,a,b)\in \mathbb{K}$ and $ i\not=j\in S$; and
\item[$\bullet$]  $\sum_{j\in S}q(j|t,i,a,b)=0, \ {\rm and} \ 0\leq q(t,i,a,b):=-q(i|t,i,a,b)<\infty $  for all $t\geq0,(i,a,b)\in \mathbb{K}$.
\end{description}
Furthermore, the model  is assumed to be {\it stable}, which means that
\begin{eqnarray}
q(i):=\sup_{t\geq 0,(a,b) \in A(i)\times B(i)}q(t,i,a,b)<\infty \label{2.3}
\end{eqnarray}
for each $ i \in S$.

The reward rate $r(t,i,a,b)$ for player 1, which also denotes the cost rate for player 2,  is a real-valued measurable function on $[0,\infty)\times\mathbb{K}$.

Finally, $g$ is a real-valued function on $S\times [0,\infty)$, which  denotes the constrained costs  for player 2  when he/she  stops the game.

To formalize what is described above, we now describe the
construction of the game process $\{x_t, t\geq 0\}$. Let
$\Omega_0:=(S\times(0,\infty))^{\infty}$,
$\Omega:=\Omega_0\bigcup\{(i_0,\theta_{1},i_1,\ldots,\theta_k,i_k,\infty,\Delta,\infty, \ldots)|$ $\ i_0\in S,  i_l\in S,\theta_{l}\in(0,\infty),$
for each $1\leq l\leq k,  k\geq1$\} (with
some $\Delta\not\in S$),  $\mathcal{F}:={\cal{B}}(\Omega)$  be the Borel  $\sigma$-algebra on  $\Omega$.
Then, we obtain the measurable space $(\Omega,\mathcal{F})$. For
each $k\geq 0$ and $\omega:=(i_0,\theta_1,i_1,\ldots,\theta_k,i_k,\ldots) \in
\Omega$, let
  $h_k(\omega):=(i_0,\theta_1,i_1,\ldots,\theta_k,i_k)$ (denoting  the $k$-component internal history), and define
\begin{eqnarray*}
X_k(\omega):=i_k, \ \ T_{0}(\omega):=0, \ \
T_{k+1}(\omega):=\theta_{1}+\theta_{2}+\ldots+\theta_{k+1}, \  T_{\infty}(\omega):=\lim_{k\rightarrow\infty}T_{k}(\omega).
\end{eqnarray*}
 Then, the state process $\{x_t,t\geq 0\}$ on $(\Omega,\mathcal{F})$ is given  by
\begin{eqnarray*}
x_t(\omega):=
 \begin{cases}
    X_k(\omega), &   ~\mbox{if $T_k(\omega)\le t<T_{k+1}(\omega)$}, \\
     \Delta, &  ~\mbox{if $t\ge T_{\infty}(\omega)$},
    \end{cases}
\end{eqnarray*}
for each $t\ge 0$ and $\omega\in \Omega$.

In what follows, the argument $\omega$ is always omitted. Evidently, $T_{k}$ ($k\geq 1$) denotes the $k$-th jump moment of
$\{x_t\}$,  $i_{k-1}$ is the state of the process on
$[T_{k-1},T_k)$, and $\theta_{k}$ plays the role of the sojourn
time at state $i_{k-1}$. We formally put $S_\Delta:=S\bigcup\{\Delta\}$, $q(\cdot|\Delta,a_\Delta,b_\Delta):\equiv 0$,
$r(\Delta,a_\Delta,b_\Delta):\equiv 0$,
$A_\Delta:=A\cup\{a_\Delta\}, B_\Delta:=A\cup\{b_\Delta\}$,
where $a_\Delta\notin A$ and $b_\Delta\notin B$ are isolated points.

 {\rm  A (control) policy $\pi^1$ of  player $1$ is given as follows: for each $t\geq 0, \omega\in \Omega$,
\begin{eqnarray*}
\pi^1(da|\omega,t)=I_{\{0\}}(t)\pi^1_0(da|i_0)+\sum_{k\geq0}I_{(T_k(\omega),T_{k+1}(\omega)]}(t) \pi^1_k(da|h_k(\omega),t-T_k(\omega))+ I_{[T_{\infty},\infty)}(t)\delta_{a_\Delta}(da),
\end{eqnarray*}
where $I_E$ denotes the indicator function on any set $E$, $\pi^{1}_0(da|i_0)$ is a stochastic kernel on $A$ given $S$,
$\pi^{1}_k(k\geq 1)$ are stochastic kernels on $A$ given $(S\times
(0,\infty))^{k+1}$ such that $\pi^{1}_k(A(i_k)|h_k(\omega),t-T_k(\omega))=1$,  and $\delta_{a_\Delta}(da)$ denotes the Dirac
measure at the point $a_\Delta$.

 A   policy $\pi^1$ for player 1 is
called Markov if there is a stochastic kernel $\pi^1(da|t,i)$ on $A_\Delta$ given
$[0,\infty)\times S_\Delta$ such that $\pi^1(da|\omega,t)=\pi^1(da|t,i)$ and
$\pi^1(A(i)|t,i)\equiv 1$ for all $i\in S$ and $t \geq 0$. We will denote by $\pi^1=\pi^1(da|t,i)$
a Markov policy.  }

Denote by $\Pi^1$ and $\Pi^1_m$ the sets of all policies and Markov  policies for player 1. The sets of all policies $\Pi^2$ and all
Markov  policies $\Pi^2_m$ for player 2 are defined, with  $B(i)$ in lieu of $ A(i)$.

Let ${\cal{F}}_t (t\geq 0)$ denote the natural filtration of $\{x_t: t\geq 0\}$, that is, ${\cal{F}}_t$ is  the sigma-algebra generalized by $(x_s, s\leq t)$. We denote by $\Phi$  the set of all   stoppings with respective to $\{{\cal{F}}_t\}$.

Using the notations above, we  next give  the intuitive description of the game. The players 1 and 2  observe {\it
continuously} the current state of the system. Whenever the system
is at state $i_0\in S$ at initial time $t_0=0$, players $k (=1,2)$ independently choose
actions $a\in A(i_0)$ and $b\in B(i_0)$ according to their control policies $\pi^1_0(da|t_0,i_0)$ and $\pi^2_0(db|t_0,i_0)$ at time $t_0$,
respectively. As a consequence of this, the followings will happen: (1)
player 1 receives an immediate reward at rate $r(t_0,i_0,a,b)$ from player 2; and (2) after the system stays in state $i_0$ for  time $\theta_1$ with the exponential distribution $e^{-\int_0^t\int_{A(i_0)\times B(i_0)}q(s,i_0,a,b)\pi^1_0(da|i_0,s)\pi^2_0(db|i_0,s)ds}dt$, it jumps to a new state $i_1 (\not=i_0)$ at time $t$  with the probability $\frac{\int_{A(i_0)\times B(i_0)}q(i_1|t,i_0,a,b)\pi_0^1(da|i_0,t)\pi_0^2(db|i_0,t)}{\int_{A(i_0)\times B(i_0)}q(t,i_0,a,b)\pi^1_0(da|i_0,t)\pi^2_0(db|i_0,t)}$, and  player 1 receives an immediate reward at rate $r(t,i_0,a,b)$ at time $t$. Thus, the history $h_1=(i_0,\theta_1,i_1)$ is observed.  After the $n-$th jump,  a history of states and sojourn times $h_n=(i_0, \theta_1, \ldots, i_{n-1},\theta_n,i_n)$ is observed. Players $k$ independently choose
actions $a\in A(i_n)$ and $b\in B(i_n)$ according to their control policies $\pi^1_n(da|h_n,t)$ and $\pi^2_n(db|h_n,t)$ at time $t$. Consequently, the system stays at $i_n$ for the holding time $\theta_{n+1}$  with the exponential distribution $e^{-\int_0^t\int_{A(i_n)\times B(i_n)}q(s,i_n,a,b)\pi^1_n(da|h_n,s)\pi^2_n(db|h_n,s)ds}dt$, and then jumps to a new  state $i_{n+1}(\not= i_n)$ at time $t$ with  probability $\frac{\int_{A(i_n)\times B(i_n)}q(i_{n+1}|t,i_n,a,b)\pi_n^1(da|h_n,t)\pi_n^2(db|h_n,t)}{\int_{A(i_n)\times B(i_n)}q(t,i_n,a,b)\pi^1_n(da|i_n,t)\pi^2_n(db|i_n,t)}$. The game repeats from the new state $i_{n+1}$ and goes on in this way. On the other hand, one  of the players (say, player 2)  can stop the game. Of course,  if player 2 stops the game  when the state is $i$  at any time $t$, then  he/she must pay player 1 a constrained cost $g(t,i)$. Given any fixed horizon horizon $T$, player $1$  tries to maximize his/her
accumulated expected $T$-horizon total rewards, while player 2 wishes to minimize the same.

For any initial distribution $\gamma$ on $S$ and  a pair of policies $(\pi^1,\pi^2)\in \Pi^1 \times \Pi^2$, there exists a unique probability measure
$\mathbb{P}_\gamma^{\pi^1,\pi^2}$ on the measurable  space $(\Omega,\mathcal{F})$ (see, for instance,  \cite{GPS-22,HLG-19}).  Let
$\mathbb{E}_\gamma^{\pi^1,\pi^2}$ be its corresponding expectation
operator, and write $\mathbb{E}_\gamma^{\pi^1,\pi^2}$ as $\mathbb{E}_i^{\pi^1,\pi^2}$  when $\gamma$ is a Dirac
measure concentrated at $i\in S$ (i.e., $\gamma(i)=1, \gamma(j)=0$ for all $j\not=i)$.

  Then, given any fixed horizon $T>0$, for  $\pi^1\in \Pi^1, \pi^2\in \Pi^2, \tau\in\Phi$, and $i\in S$, the $T$-horizon {\it total} payoff  criterion is defined as
\begin{eqnarray}
J(i,\pi^1;\pi^2,\tau)=&\mathbb{E}_i^{\pi^1,\pi^2}\left[\int_{0}^{\tau\wedge T} \int_{A}\int_{B}r(t,x_t(\omega),a,b)\pi^1(da|\omega,t)\pi^2(db|\omega,t)dt+ g(\tau\wedge T, x_{\tau\wedge T})\right]  \label{2.4}
\end{eqnarray}
provided that the expectations are well defined, where $c\wedge d:=\min\{c,d\}$ for real numbers $c$ and $d$.

As is well known, the functions on $S$ defined as
\begin{eqnarray*}
J_*(i):=\sup_{\pi^1\in \Pi^1} \inf_{(\pi^2,\tau)\in
\Pi^2\times\Phi} J(i,\pi^1;\pi^2,\tau),    \ {\rm and} \ J^*(i):=\inf_{(\pi^2,\tau)\in \Pi^2\times\Phi} \sup_{\pi^1\in
\Pi^1} J(i,\pi^1;\pi^2,\tau) \label{3.2}
\end{eqnarray*}
are called the {\it lower value} and   {\it upper value},
respectively, of the  game. It is clear that $J_*(i)\leq J^*(i).$

\noindent
\begin{defn} If $J_*(i)=J^*(i)$ for all $i\in S$, then the
{\it common}  function is called the  value of the game and is
denoted by $J(i)$.
\end{defn}

 \begin{defn} Suppose that the game has a value
 $J(i)$. Then a strategy $\pi^1_*\in \Pi^1$ is said
 to be optimal for player 1 if
 \begin{eqnarray}
 \inf_{(\pi^2,\tau) \in \Pi^2\times\Phi} J(i,\pi^1_*;\pi^2,\tau)=J(i) \ \ \ \
 \forall \ i\in S. \label{2.5}
\end{eqnarray}
Similarly, $(\pi^2_*,\tau_*) \in \Pi^2\times\Phi$ is optimal for player 2 if
\begin{eqnarray}
 \sup_{\pi^1\in \Pi^1} J(i,\pi^1;\pi^2_*,\tau_*)=J(i) \ \ \ \
 \forall \ i\in S. \label{2.6}
\end{eqnarray}
If $\pi^1_*$ and $(\pi^2_*,\tau_*)$ are  optimal for the players, then
$(\pi^1_*;\pi^2_*,\tau_*)$ is called a Nash equilibrium.
\end{defn}

 The aim of this paper is to give conditions for the existence   of the value and a Nash equilibrium.

\section{Preliminaries}

 In this section, we present some   preliminary facts for our arguments below.

First, for the regularity of the process $\{x_t,t\geq 0\}$ and the finiteness of the performance $ J(i,\pi^1;\pi^2,\tau)$,  as in \cite{GPS-22,HLG-19}, we need the following Assumption, which is the generalization of bounded transition rates, and   which is  satisfied by all the examples  with unbounded transition rates in \cite{GPS-22,HLG-19}.

\begin{ass}\label{As-1}
{\rm There exist a real-valued  function $V_0\geq1$ on $S$ and constants
$c_0\geq 1$, $M_0\geq 1$ such that
\begin{description}
\item[(a)] \  $\sum_{j\in S}V_0(j)q(j|t,i,a,b)\leq c_0V_0(i),$ \emph{\rm {for all}} $t\geq 0,(i,a,b)\in \mathbb{K}$;
\item[(b)] $\max \{q(i),|r(t,i,a,b)|, |g(t,i)|\} \leq M_0V_0(i)$ for all $t\geq 0, (i,a,b)\in \mathbb{K}$, with $q(i)$ as in (\ref{2.3});
 \end{description}}
\end{ass}
The following two lemmas summarize some consequences of Assumption \ref{As-1}.
\begin{lem}\label{Le-3.1} {\rm Under Assumption \ref{As-1}, for each $(\pi^1,\pi^2)\in\Pi_1\times\Pi_2$, the following assertions hold.
\begin{description}
\item[(a)]   $\mathbb{P}_{i}^{\pi^1,\pi^2}(x_t\in S)=1$,   for each $t\geq 0$.
\item[(b)] $\mathbb{E}_i^{\pi^1,\pi^2}[\int_0^t \int_{A}\int_{B}|r(t,x_t,a,b)|\pi^1(da|\omega,t)\pi^2(db|\omega,t)dt] \leq e^{c_0t}V_0(i)$   for all $t\geq 0$ and $i\in S$, with $M_0,V_0$ as in Assumption \ref{As-1};
\end{description}}
\end{lem}
\begin{proof} These results follow from  Lemma 3.1 in \cite{GZ-17}.
\end{proof}
Lemma \ref{Le-3.1}(a) and Lemma \ref{Le-3.1}(b)   imply that the process $\{x_t, t\geq 0\}$ is regular (i.e., non-explosive) and that the performance criterion $J(i,\pi^1;\pi^2,\tau)$ is defined well, respectively. Our arguments below need the analog of the
Ito-Dynkin formula for the   process $\{x_t, t\geq 0\}$. To serve this,  as in  \cite{GPS-22,HLG-19}, we introduce some additional assumptions and notations.
\begin{ass}\label{As-2} {\rm
Let the function $V_0$ be as in Assumption \ref{As-1}.
   There exist a real-valued  function $V_1\geq 1$ on $S$, constants $c_1\geq 1$, and $M_1\geq 1$ such that
\begin{description}
\item[(a)] $\sum_{j\in S}V_1(j)q(j|t,i,a,b)\leq
c_1V_1(i)+b_1$,  for all $t\geq 0,(i,a,b)\in \mathbb{K}$;
\item[(b)]  $ V_0(i)(1+q(i))\leq M_1V_1(i)$ for all $i\in S$,  with
$q(i)$ as in (\ref{2.3}).
\end{description}}
\end{ass}

For $t\geq 0,i,j\in S,  \lambda\in P(A(i))$ and $\mu\in P(B(i)), \pi^k\in\Pi_m^k (k=1,2)$, let
\begin{eqnarray*}
&&q(j|t,i,\lambda,\mu):=\int_{A(i)}\int_{B(i)} q(j|t,i,a,b)\mu(db)\lambda(da), \  \ \  q(j|t,i,\pi^1,\pi^2):=q(j|t,i,\pi^1(\cdot|t,i),\pi^2(\cdot|t,i)),  \  \  \ \ \label{5.3} \\
&&r(t,i,\lambda,\mu):=\int_{A(i)}\int_{B(i)} r(t,i,a,b)\mu(db)\lambda(da), \ \ \ \ \  \ \     r(t,i,\pi^1,\pi^2):=r(t,i,\pi^1(\cdot|t,i),\pi^2(\cdot|t,i)), \ \ \ \ \\
&& p(j|t,i,\lambda,\mu):= \frac{q(j|t,i,\lambda,\mu)}{M_0V_0(i)}+\delta_i(j), \ \ \ { \rm  where}  \ \delta_i(i):=1 \ {\rm and} \ \delta_i(j):=0 \ {\rm for } \  j\not=i.
\end{eqnarray*}

 Moreover, for the $V_k (k=0,1)$  as in   Assumption \ref{As-1}, \ref{As-2}, a real-valued function $\varphi$ on $[0,T]\times S$ is called   $V_k$-bounded if the $V_k$-weighted norm
 of $\varphi$, $\|\varphi\|_{V_k}:=\sup_{(t,x)\in [0,T]\times S}\frac{|\varphi(t,x)|}{V_k(x)}$ is finite. We denote by $\mathbb{B}_{V_k}([0,T]\times S)$ the Banach space
 of all $V_k$-bounded   functions on $[0,T]\times S$.

 \begin{rem} \label{Re-3.1}{\rm Given   $i\in S$ and $\varphi\in \mathbb{B}_{V_0}([0,T]\times S)$ such that the  partial derivative $\frac{d}{dt}\varphi(t,i)$ exist for almost everywhere (a.e.) $t\in [0,T]$,we introduce a real-valued function $\varphi'$ on  $[0,T]\times S$ as follows:
  \begin{eqnarray*}
 \varphi'(t,i):=
  \begin{cases}
 \frac{d}{dt}\varphi(t,i), \ \ & {\rm  when } \ \frac{d}{dt}\varphi(t,i) \ {\rm exists}; \\
 \sup_{\lambda\in P(A(i))}\inf_{\mu\in P(B(i))}[r(t,i,\lambda,\mu)+\sum_{j\in S}\varphi(t,j)q(j|t,i,\lambda,\mu)] ,    & {\rm  otherwise }.
    \end{cases}
      \end{eqnarray*}}
      \end{rem}
 When $\frac{d}{dt}\varphi(t,i)$ exist for a.e. $t\in [0,T]$, by Remark \ref{Re-3.1} we see that $\varphi'(t,i)$ is defined well on $[0,T]\times S$. Thus, it is suitable to  let
  $$  \mathbb{B}_{V_0,V_1}^{1}([0,T]\times S):=\{\varphi\in \mathbb{B}_{V_0}([0,T]\times S): \varphi' \in \mathbb{B}_{V_1}([0,T]\times S)\}.$$
In addition to the assumptions above, we also need the  standard continuity-compactness condition:
\begin{ass}\label{As-3} {\rm For each $t,t'\in [0,T], i,j\in S$, the following holds:
\begin{description}
\item[(a)] $A(i)$ and $B(i)$ are compact;
 \item[(b)] $r(t,i, a,b), q(j|t,i,a,b)$ and $\sum_{j\in S} V_0(j)q(j|t,i,a,b)$ are continuous in $(a,b)\in A(i)\times B(i)$.
\item[(c)] $|g(t,i)-g(t',i)|\leq M_2V_1(i)|t-t'|$, with some constant $M_2>0$, and $V_1$ as in Assumption \ref{As-2}.
\end{description}}
\end{ass}
Obviously, Assumption \ref{As-3} implies that $r(t,i, \lambda,\mu), q(j|t,i,\lambda,\mu)$ and $\sum_{j\in S} V_0(j)q(j|t,i,\lambda,\mu)$ are continuous in $(\lambda,\mu)\in P(A(i))\times P(B(i))$ (for any fixed $i,j\in S, t\geq 0$).

With the data $c_0,b_0,M_0, V_0$ as in Assumption \ref{As-1}, we define a sequence $\{u_n\}$ of functions $u_n$ on $[0,T]\times S$ as follows:  For each $t\in[0,T],i\in S, n\geq 0$, let
\begin{eqnarray}
u_0(t,i):= \frac{M_0}{c_0}[c_0e^{c_0(T-t)}+e^{c_0(T-t)}-1]V_0(i), \label{3.1}
\end{eqnarray}
and
\begin{eqnarray}
&&u_{n+1}(t,i):=e^{-M_0V_0(i)(T-t)}g(t,i)\nonumber \\
  &&     \ \ \ \     +\int_0^{T-t}e^{-M_0V_0(i)s}\sup_{\lambda\in P(A(i))}\inf_{\mu\in P(B(i))}\bigg\{r(s,i,\lambda,\mu)+M_0V_0(i)\sum_{j\in S} u_n(s,j)p(j|s,i,\lambda,\mu)\bigg\}ds. \ \ \ \ \  \ \  \label{3.2}
\end{eqnarray}

\begin{lem}\label{Le-3.2} {\rm Under Assumptions \ref{As-1}, \ref{As-2} and \ref{As-3}, the above sequence $\{u_n\}$ satisfies  the following.
\begin{description}
\item[(a)] $u_{n+1}\leq u_n$ for $n\geq 0$, and thus the limit $u_*(t,i):=\lim_{n\to\infty}  u_n(t,i)$ exists for $t\in [0,T],i\in S$;
 \item[(b)] the function $u_*$ above is in $\mathbb{B}_{V_0,V_1}^{1}([0,T]\times S)$  and satisfies the following equation:
\begin{eqnarray}
\begin{cases}
 u_*'(t,i)=-\sup_{\lambda\in P(A(i))}\inf_{\mu\in P(B(i))}[r(t,i,\lambda,\mu)+\sum_{j\in S} u_*(t,j)q(j|t,i,\lambda,\mu)]     \\
 u_*(T,i)=g(T,i) \label{C-E}
    \end{cases}
 \end{eqnarray}
 for all $(t,i)\in [0,T]\times S$;
      \item[(c)] $u_*(0,i)=\sup_{\pi^1\in \Pi^1_m} \inf_{\pi^2\in \Pi^2_m}J(t,i,\pi^1,\pi^2)=\inf_{\pi^2\in \Pi^2_m}\sup_{\pi^1\in \Pi^1_m} J(t,i,\pi^1,\pi^2)$
\end{description}
}
\end{lem}
\begin{proof}  Obviously, these conclusions follow from Proposition 4.1 and Theorem 4.1 in \cite{GZ-17}.
\end{proof}

Considering the dependence of the $u_*(t,i)$ in Lemma \ref{Le-3.2} on the terminal term $g(T,i)$ with any given $T>0$,  we will denote the $u_*(t,i)$ by $u_*(t,i;g(T))$.  Using the notation,  we piecewise construct a sequence $\{\psi_n, n\geq 1\}$ of functions $\psi_n$ on $[0,T]\times S$  as follows:

 First, given $n\geq 1$, let $$t_n^k:=\frac{Tk}{n} \ {\rm for } \ k=0,1,\ldots, n; \ \ \  {\rm and} \  \psi_n(T,i):=g(T,i) \ {\rm for } \ i\in S.$$ Assume that $\psi_n$ has been defined on $ [t_n^{k+1},T]$, we define a function $\psi_n^k$ on $[t_n^k,t_n^{k+1}]\times S$ by
 \begin{eqnarray}
  \psi_n^k(t,i):=u_*(t,i;\psi_n(t_n^{k+1})) \ \ \ \  \forall t\in [t_n^k,t_n^{k+1}], \label{3.3}
 \end{eqnarray}
 which is used to define $\psi_n$ on $[t_n^k,t_n^{k+1}]\times S$ by
 \begin{eqnarray}
  \psi_n(t,i):=\psi_n^k(t,i)\wedge g(t,i)  \ \ \ \  \forall t\in [t_n^k,t_n^{k+1}]. \label{3.5}
 \end{eqnarray}
In this way, by induction on $k=n-1,\ldots, 0$, we obtain a function $\psi_n$ on $[0,T]\times S$.

 From (\ref{3.3}) and Lemma \ref{Le-3.2}(b),  for a.e.  $t\in [t_n^k,t_n^{k+1}], i\in S$, we have
\begin{eqnarray}
	\begin{cases}
		\frac{d}{dt} \psi_n^k(t,i)=-\sup_{\lambda\in P(A(i))}\inf_{\mu\in P(B(i))}[r(t,i,\lambda,\mu)+\sum_{j\in S}\psi_n^k(t,j)q(j|t,i,\lambda,\mu)], \label{3.4} \\
		\psi_n^k(t^{k+1}_n,i)=\psi_n(t_n^{k+1},i) \ \ \ \ \  \forall  i\in S, 0\leq k<n.
	\end{cases}
\end{eqnarray}
Given any $n\geq 1, k=0,\ldots, n-1$, by Lemma  \ref{Le-3.2}(b,c) we see that $\psi_n^k(t,i)$ is the value from time $t$ to   $t_n^{k+1}$  of the $t_n^{k+1}$-horizon game with the terminal payoff function $\psi_n(t_n^{k+1},i)$. Thus, considering   change of the  terminal payoffs $\psi_n(t_n^{k+1},i)$ in (\ref{3.4})  over $n$ and $k$, we call  (\ref{3.4}) a system of continuous-time zero-sum Markov games with finite horizon, and $\psi_n^k(t,i)$ the values of the games in the system.

 \begin{lem}\label{Le-3.3} {\rm Under Assumptions \ref{As-1}, \ref{As-2} and \ref{As-3}, if $k=0,\ldots, n-1$ with $n>1$, then
 \begin{description}
 \item[(a)] $\max\{|\psi_n^k(t,i)|,|\psi_n(t,i)|, q(i)\} \leq L_1V_0(i)$ for all $(t,i)\in [0,T]\times S$, with $L_1:=M_0(c_0+1)e^{c_0T}$;
 \item[(b)] $|\psi_n^k(s,i)-\psi_n^k(s',i)|\leq L_2V_1(i)|s-s'|$ for $s,s'\in [t_n^k,t_n^{k+1}]$, with $L_2:=(M_0+2L_1+c_0L_1)M_1$.
  \end{description}}
 \end{lem}
 \begin{proof} (a) Since $c_0,M_0\geq 1$, by Lemma \ref{Le-3.2} and (\ref{3.1}) as well as (\ref{3.3}), we see that (a) is true.

 (b)  For   $(t,i)\in [0,T]\times S, \lambda\in P(A(i)), \mu\in P(B(i))$, by  Assumptions \ref{As-1},\ref{As-2} and (a)  we have
 \begin{eqnarray*}
 |r(t,i,\lambda,\mu)+\sum_{j\in S}\psi_n^k(t,j)q(j|t,i,\lambda,\mu)|&\leq& M_0V_0(i)+\sum_{j\in S} L_1V_0(j)|q(j|t,i,\lambda,\mu)|  \nonumber \\
                                                                    &\leq& M_0V_0(i)+2L_1q(i)V_0(i)+L_1\sum_{j\in S}V_0(j)q(j|t,i,\lambda,\mu) \nonumber \\
                                                                    &\leq& M_0V_0(i)+2L_1q(i)V_0(i)+c_0L_1V_0(i)\\
                                                                    &\leq& (M_0M_1+2L_1M_1+c_0L_1M_1)V_1(i),
  \end{eqnarray*}
 which,together with (\ref{3.4}) and the arbitrariness of $(t,i, \lambda, \mu)$, gives (b).
  \end{proof}
  \begin{lem}\label{Le-3.4} {\rm Under Assumptions \ref{As-1}, \ref{As-2} and \ref{As-3}, if $k=0,\ldots, n-1$ with $n>1$, then
  $$|\psi_n(s,i)-\psi_n(s',i)|\leq L_3V_1(i)|s-s'| \  \forall s,s'\in [0,T], i\in S, \  {\rm   with} \  L_3:=L_2+M_2.$$
  }\end{lem}
 \begin{proof} First, for any given $s,s'\in [0,T]$ with $s,s'\in [t_n^k,t_n^{k+1}]$ for some  $0\leq k \leq n-1$. Without loss of generalization, we assume that $\psi_n(s,i)>\psi_n(s',i)$. Then, we consider the following two cases.\\
 Case 1: $\psi_n(s,i)<g(s,i)$. Then,  $\psi_n(s,i)=\psi_n^k(s,i)$ (by (\ref{3.5})). Thus, by Lemma \ref{Le-3.3}(b)  we have
 \begin{eqnarray}
 |\psi_n(s,i)-\psi_n(s',i)|=\psi_n(s,i)-\psi_n(s',i)=\psi_n^k(s,i)-\psi_n^k(s',i)\leq  L_2V_1(i)|s-s'|.\label{3.6}
 \end{eqnarray}
 Case 2: $\psi_n(s,i)=g(s,i)$: This, together with Assumption \ref{As-3}(c) and (\ref{3.5}), gives
  \begin{eqnarray}
 |\psi_n(s,i)-\psi_n(s',i)|=\psi_n(s,i)-\psi_n(s',i)\leq g(s,i)-g(s',i)\leq M_2V_1(i)|s-s'|.\label{3.7}
 \end{eqnarray}
Combine (\ref{3.6}) with (\ref{3.7}) gives
\begin{eqnarray}
|\psi_n(s,i)-\psi_n(s',i)|\leq (L_2+M_2)V_1(i)|s-s'| \ \ {\rm  with}  \ s,s' \in [t_n^k,t_n^{k+1}] \ {\rm for \ some} \ k.  \label{3.8}
\end{eqnarray}

Finally,  for   $s,s'\in [0,T]$ with $s\in [t_n^k,t_n^{k+1}], s'\in [t_n^{k'},t_n^{k'+1}]$ for some $0\leq k<k'<n$, by (\ref{3.8})  we have
 \begin{eqnarray*}
 |\psi_n(s,i)-\psi_n(s',i)|&\leq& |\psi_n(s,i)-\psi_n(t_n^{k+1},i)|+\cdots+|\psi_n(s',i)-\psi_n(t_n^{k'},i)|\\
                            &\leq& L_3V_1(i)[|s-t_n^{k+1}|+|t_n^{k+2}-t_n^{k+1}|+\cdots+|s'-t_n^{k'}| \\
                            &=& L_3V_1(i)|s-s'|,
 \end{eqnarray*}
which proves the conclusion above.
   \end{proof}
Lemma \ref{Le-3.4} implies that $\psi_n(\cdot,i)$ is absolutely continuous, and then has a finite total   variation on $[0,T]$ (for any fixed $i\in S$). Thus, the partial derivative $\frac{d}{dt}\psi_n(t,i)$ exist for a.e. $t\in [0,T]$. Moreover, by Lemma \ref{Le-3.1} we see that $\psi_n\in \mathbb{B}_{V_0}([0,T]\times S)$ and $\psi_n'(t,i)$ is defined well on $[0,T]$.

 \begin{lem}\label{Le-3.5} {\rm Under Assumptions \ref{As-1}, \ref{As-2} and \ref{As-3}, for any given $i\in S$, if $t\in [0,T]$ is such that $\psi_n(t,i)<g(t,i)$, then
  $$\psi_n'(t,i)\leq -\sup_{\lambda\in P(A(i))}\inf_{\mu\in P(B(i))}[r(t,i,\lambda,\mu)+\sum_{j\in S}\psi_n(t,j)q(j|t,i,\lambda,\mu)].$$
  }\end{lem}
\begin{proof} By Remark \ref{Re-3.1}  we only need to consider the case that the derivative $\frac{d}{dt}\psi_n(t,i)$ exists at $t$.  First, suppose that $t\in (t_n^k,t_n^{k+1})$ for some $0\leq k\leq n$. Then, by $\psi_n(t,i)<g(t,i)$ and (\ref{3.5}) we have
$\psi_n(t,i)=\psi_n^k(t,i)<g(t,i)$. Thus, by the continuity of $\psi_n(\cdot,i)$ and $g(\cdot,i)$ on $[0,T]$, we have
\begin{eqnarray*}
\frac{d}{dt}\psi_n^k(t,i)=\frac{d}{dt}\psi_n(t,i),
\end{eqnarray*}
which,together with Lemma \ref{Le-3.2} and (\ref{3.3})-(\ref{3.5}), gives
\begin{eqnarray}
\frac{d}{dt}\psi_n(t,i)=\frac{d}{dt}\psi_n^k(t,i)=-\sup_{\lambda\in P(A(i))}\inf_{\mu\in P(B(i))}[r(t,i,\lambda,\mu)+\sum_{j\in S}\psi_n^k(t,j)q(j|t,i,\lambda,\mu)]. \label{3.9}
\end{eqnarray}
Thus, since  $\psi_n(t,j)\leq \psi_n^k(t,j)$ and $q(j|t,i,\lambda,\mu)\geq 0$ for   $j\not=i, \psi_n(t,i)=\psi_n^k(t,i)$, by (\ref{3.9}) we have
\begin{eqnarray}
\frac{d}{dt}\psi_n(t,i)\leq -\sup_{\lambda\in P(A(i))}\inf_{\mu\in P(B(i))}[r(t,i,\lambda,\mu)+\sum_{j\in S}\psi_n(t,j)q(j|t,i,\lambda,\mu)] \ \ \ \forall  t\in (t_n^k,t_n^{k+1}). \label{3.10}
\end{eqnarray}
This gives the desirable result for the case of  $t\not=t_n^k$ for all $0\leq k\leq n$.

 We next consider the case when $t=t_n^{k+1}$ for some $0\leq k\leq n-1$.  By the continuity of $\psi_n(\cdot,i)$ and $g(\cdot,i)$  on $[0,T]$ and $\psi_n(t_n^{k+1},i)<g(t_n^{k+1},i)$, there exists a constant $\delta>0$ such that
 \begin{eqnarray*}
  \psi_n(t',i)<g(t',i) \ \forall t'\in (t_n^{k+1}-\delta, t_n^{k+1}+\delta),
  \end{eqnarray*}
 which, together with (\ref{3.3}) and (\ref{3.5}), gives
  \begin{eqnarray*}
  \psi_n(t',i)=\psi_n^k(t',i) \ \ \ \forall   t'\in (t_n^{k+1}-\delta, t_n^{k+1}).
  \end{eqnarray*}
 Thus, by $\psi_n(t_n^{k+1},j)\leq \psi_n^k(t_n^{k+1},j)$ for $j\not=i$, and $\psi_n^k(t_n^{k+1},i)=\psi_n(t_n^{k+1},i)$ (by (\ref{3.5})),  we have
   \begin{eqnarray}
\frac{d}{dt}\psi_n(t_n^{k+1},i)&=&\frac{d^-}{dt^-}\psi_n^k(t_n^{k+1},i) \nonumber \\
                               &=&-\sup_{\lambda\in P(A(i))}\inf_{\mu\in P(B(i))}[r(t_n^{k+1},i,\lambda,\mu)+\sum_{j\in S}\psi_n^k(t_n^{k+1},j)q(j|t_n^{k+1},i,\lambda,\mu)] \nonumber \\
                                                                       &\leq&-\sup_{\lambda\in P(A(i))}\inf_{\mu\in P(B(i))}[r(t_n^{k+1},i,\lambda,\mu)+\sum_{j\in S}\psi_n(t_n^{k+1},j)q(j|t_n^{k+1},i,\lambda,\mu)], \label{3.11}
\end{eqnarray}
 where $\frac{d^-}{dt^-}$ denotes the left-hand derivative. Combine (\ref{3.10})  with (\ref{3.11}) gives the desirable result.
\end{proof}

\begin{lem}\label{Le-3.6} {\rm Under Assumptions \ref{As-1}, \ref{As-2} and \ref{As-3}, for any given $i\in S$, $s,s'\in [0,T]$, we have
\begin{eqnarray*}
\psi_n(s,i)-\psi_n(s',i)\geq -\int_{s'}^{s}\sup_{\lambda\in P(A(i))}\inf_{\mu\in P(B(i))}[r(t,i,\lambda,\mu)+\sum_{j\in S}\psi_n(t,j)q(j|t,i,\lambda,\mu)]dt-\frac{W(i)}{n},
\end{eqnarray*}
where $W(i):=2TL_3V_1(i)+2T^2W_1(i)+2TW_2(i)$, with $W_1(i):=2L_3q(i)V_1(i)+L_3(c_1V_1(i)+b_1)$ and $W_2(i):=M_0V_0(i)+2L_1M_1q(i)V_1(i)+L_1c_0M_1V_1(i).$}
\end{lem}
\begin{proof} For the given $s,s'$, let $m,l\in\{0,\ldots,n-1\}$ be such that $m\leq l$ and $s'\in [t_n^m,t_n^{m+1}], s\in [t_n^l,t_n^{l+1}]$.  Then, by Lemma \ref{Le-3.4}, we have
\begin{eqnarray}
|\psi_n(s,i)-\psi_n(t_n^l,i)|\leq \frac{TL_3}{n} V_1(i), \ \  |\psi_n(t_n^{m+1},i)-\psi_n(s',i)|\leq \frac{T L_3}{n} V_1(i). \label{3.12}
\end{eqnarray}
On the other hand, $\psi_n(\cdot,i)\leq \psi_n^k(\cdot,i)$ together with (\ref{3.4}),   we have
\begin{eqnarray*}
\psi_n(s,i)-\psi_n(s',i)&=&\psi_n(s,i)-\psi_n(t_n^l,i)+\psi_n(t_n^{m+1},i)-\psi_n(s',i)+\sum_{k=m+1}^{l-1} [\psi_n(t_n^{k+1},i)-\psi_n(t_n^k,i)] \nonumber \\
                      &\geq &\psi_n(s,i)-\psi_n(t_n^l,i)+\psi_n(t_n^{m+1},i)-\psi_n(s',i)+\sum_{k=m+1}^{l-1} [\psi_n^k(t_n^{k+1},i)-\psi_n^k(t_n^k,i)], \nonumber
\end{eqnarray*}
which, together with (\ref{3.12}) and (\ref{3.4}), gives
\begin{eqnarray}
\psi_n(s,i)-\psi_n(s',i)&\geq &-\frac{2TL_3}{n} V_1(i)+\sum_{k=m+1}^{l-1} [\psi_n^k(t_n^{k+1},i)-\psi_n^k(t_n^k,i)] \nonumber \\
                       &=&-\frac{2TL_3}{n} V_1(i)-\sum_{k=m+1}^{l-1} \int_{t_n^k}^{t_n^{k+1}} \mathbb{H}(t,i,\psi_n^k(t,\cdot))]dt,\label{3.13}
\end{eqnarray}
 where, for any function $u \in M_{V_0}(S)$,
 \begin{eqnarray}
 \mathbb{H}(t,i,u):=\sup_{\lambda\in P(A(i))}\inf_{\mu\in P(B(i))}[r(t,i,\lambda,\mu)+\sum_{j\in S}u(j)q(j|t,i,\lambda,\mu)].\label{3.14}
  \end{eqnarray}
Moreover, since $\psi_n^k(t_n^{k+1},\cdot)=\psi_n(t_n^{k+1},\cdot)$ (by (\ref{3.5})), we have
\begin{eqnarray}
\mathbb{H}(t,i,\psi_n^k(t,\cdot))&=&\mathbb{H}(t,i,\psi_n(t,\cdot))+\mathbb{H}(t,i,\psi_n^k(t,\cdot))-\mathbb{H}(t,i,\psi_n^k(t_n^{k+1},\cdot)) \nonumber  \\
                  & &   \  +\mathbb{H}(t,i,\psi_n(t_n^{k+1},\cdot))-\mathbb{H}(t,i,\psi_n(t,\cdot)). \label{3.15}
                  \end{eqnarray}
For any $t\in [t_n^k,t_n^{k+1}], \lambda\in P(A(i)), \mu\in P(B(i))$, by Lemma \ref{Le-3.3} and  (\ref{3.14}),  we have
\begin{eqnarray}
|\mathbb{H}(t,i,\psi_n^k(t,\cdot))-\mathbb{H}(t,i,\psi_n^k(t_n^{k+1},\cdot)|&\leq& \sum_{j\in S}|\psi_n^k(t,j)-\psi_n^k(t_n^{k+1},j)||q(j|t,i,\lambda,\mu)| \nonumber \\
                                                &\leq& [2L_2q(i)V_1(i)+L_2\sum_{j\in S} V_1(j)q(j|t,i,\lambda,\mu)] |t-t_n^{k+1}| \nonumber \\
                                                 &\leq& [2L_2q(i)V_1(i)+L_2(c_1(V_1(i)+b_1)] |t-t_n^{k+1}|.  \label{3.16}
\end{eqnarray}
Also, it follows from Lemma \ref{Le-3.4} and  (\ref{3.14}) that
\begin{eqnarray*}
|\mathbb{H}(t,i,\psi_n(t,\cdot))-\mathbb{H}(t,i,\psi_n(t_n^{k+1},\cdot))|&\leq& \sum_{j\in S}|\psi_n(t,j)-\psi_n(t_n^{k+1},j)||q(j|t,i,\lambda,\mu)| \nonumber \\
                                                &\leq& [2L_3q(i)V_1(i)+L_3\sum_{j\in S} V_1(j)q(j|t,i,\lambda,\mu)] |t-t_n^{k+1}| \nonumber \\
                                                 &\leq & [2L_3q(i)V_1(i)+L_3(c_1V_1(i)+b_1)]|t-t_n^{k+1}|,
\end{eqnarray*}
which,together with (\ref{3.15})-(\ref{3.16}) and $L_3>L_2$, gives
\begin{eqnarray}
\mathbb{H}(t,i,\psi_n^k(t,\cdot)) \leq \mathbb{H}(t,i,\psi_n(t,\cdot))+2W_1(i)|t-t_n^{k+1}|\leq \mathbb{H}(t,i,\psi_n(t))+\frac{2T}{n} W_1(i) \ \ \ \forall t\in [t_n^k,t_n^{k+1}]. \label{3.17}
\end{eqnarray}
Furthermore, by Lemma \ref{Le-3.3} and  (\ref{3.14}) we have
\begin{eqnarray}
|\mathbb{H}(t,i,\psi_n(t,\cdot)|&\leq & M_0V_0(i)+2L_1q(i)V_0(i)+L_1\sum_{j\in S} q(j|t,i,\lambda,\mu)V_0(j) \nonumber \\
                &\leq & M_0V_0(i)+2L_1M_1q(i)V_1(i)+L_1c_0M_1V_1(i)=W_2(i) \ \ \forall t\in [0,T]. \label{3.19}
\end{eqnarray}
On the other hand, since  $|s'-t_n^{m+1}|\leq \frac{T}{n}$ and $|s-t_n^l|\leq \frac{T}{n}$, by (\ref{3.19}) we have
\begin{eqnarray}
|\int_{s'}^{t_n^m} \mathbb{H}(t,i,\psi_n(t))dt| \leq \frac{T}{n}W_2(i), | \int^s_{t_n^l}\mathbb{H}(t,i,\psi_n(t,\cdot))dt| \leq  \frac{T}{n}W_2(i). \label{3.20}
\end{eqnarray}
 and (\ref{3.13}) and (\ref{3.17}), gives
\begin{eqnarray*}
\psi_n(s,i)-\psi_n(s',i)&\geq&-\frac{2TL_3}{n} V_1(i)-\sum_{k=m+1}^{l-1} \int_{t_n^k}^{t_n^{k+1}}\mathbb{H}(t,i,\psi_n^k(t,\cdot))]dt \nonumber \\
                     &\geq&-\frac{2TL_3}{n} V_1(i)-\sum_{k=m+1}^{l-1} \int_{t_n^k}^{t_n^{k+1}}[\mathbb{H}(t,i,\psi_n(t,\cdot))+\frac{2T}{n} W_1(i)]dt \nonumber \\
                     & &-\frac{2T}{n} W_2(i)-\int_{s'}^{t_n^{m+1}} \mathbb{H}(t,i,\psi_n(t))dt-\int^s_{t_n^l}\mathbb{H}(t,i,\psi_n(t,\cdot))dt \nonumber \\
                     &=&-\frac{2TL_3}{n} V_1(i)-\frac{2T}{n}W_2(i)-\frac{2T(t_n^l-t_n^{m+1})}{n}W_1(i)-\int_{s'}^s \mathbb{H}(t,i,\psi_n(t,\cdot))dt\nonumber \\
                     &\geq &-\frac{2TL_3}{n} V_1(i)-\frac{2T}{n}W_2(i) -\frac{2T^2} {n}W_1(i)-\int_{s'}^s \mathbb{H}(t,i,\psi_n(t,\cdot))dt\nonumber \\
                    &=&-[2TL_3V_1(i)+2TW_2(i)+2T^2W_1(i)]\frac{1}{n}-\int_{s'}^s \mathbb{H}(t,i,\psi_n(t,\cdot))dt\nonumber\\
                    &=&-W(i)\frac{1}{n}-\int_{s'}^s \mathbb{H}(t,i,\psi_n(t,\cdot))dt.
\end{eqnarray*}
 \end{proof}

\section{ The existence of the value and Nash equilibria}

In this section we    prove the existence of the value and a Nash equilibrium for this game.

We next give the first  main result on the Shapley equation.

\begin{thm}\label{Th-4.1} {\rm Under  Assumptions \ref{As-1},\ref{As-2} and \ref{As-3}, the following assertions hold.
\begin{description}
 \item[(a)]  There is a subsequence $\{\psi_{n_m}\}$ of $\{\psi_n\}$ such that the limit $\psi_*(t,i):=\lim_{n_m\to\infty}\psi_n(t,i)$ exists for all $(t,i)\in [0,T]\times S$;
  \item[(b)] $|\psi_*(t,i)|\leq L_1 V_0(i)$ for all $(t,i)\in [0,T]\times S$;
 \item[(c)] $\psi_*(t,i)\leq g(t,i)$ and $\psi_*(T,i)=g(T,i)$   for all $(t,i)\in [0,T]\times S$;
 \item[(d)] For any fixed  $i\in S$, the derivative $ \frac{d}{dt}\psi_*(t,i)$ exist for a.e. $t\in [0,T]$, and
  \begin{eqnarray}
  \psi_*'(t,i)\geq -\sup_{\lambda\in P(A(i))}\inf_{\mu\in P(B(i))}[r(t,i,\lambda,\mu)+\sum_{j\in S}\psi_*(t,j)q(j|t,i,\lambda,\mu)] \  \ \forall   \  t\in [0,T];   \ \ \label{4.1}
  \end{eqnarray}
\item[(e)] For any $i\in S$, if the derivative $ \frac{d}{dt}\psi_*(t,i)$ exists for some $t\in [0,T]$ and $\psi_*(t,i)<g(t,i)$, then
  $$\psi_*'(t,i)=-\sup_{\lambda\in P(A(i))}\inf_{\mu\in P(B(i))}[r(t,i,\lambda,\mu)+\sum_{j\in S}\psi_*(t,j)q(j|t,i,\lambda,\mu)].$$
\end{description}}
\end{thm}
\begin{proof} (a)-(b). Obviously, it follows from (\ref{3.3}) and (\ref{3.4})  that $\psi_n^{n-1}(T,i)=g(T,i)$ for all $i\in S$, which together with (\ref{3.5}) gives
\begin{eqnarray}
\psi_n(T,i)=g(T,i) \ \ \ \ \forall i\in S. \label{4.2}
\end{eqnarray}
 Moreover,  by Lemma \ref{Le-3.4}, $\{\psi_n, n\geq 1\} $ is equi-continuous on $[0,T]\times S$ for any given $i\in S$. Thus, the Arela-Ascoli theorem ensures the existence of a continuous $\psi_*$ on $[0,T]\times S$, such that
\begin{eqnarray}
\lim_{n\to\infty} \psi_n(t,i)=\psi_*(t,i)  \ {\rm uniformly \ in \ } t\in [0,T] \ {\rm \ (for \ any \ given  \ } i\in S), \label{4.3}
\end{eqnarray}
which, together with Lemma \ref{Le-3.3} and (\ref{4.2}), verifies  (a,b,c).

(d) Given any $i\in S$, by Lemma \ref{Le-3.4} and (\ref{4.3}), we have
\begin{eqnarray*}
 |\psi_*(t,i)-\psi_*(t',i)|=|\lim_{n\to\infty}[\psi_n(t,i)-\psi_n(t',i)]|\leq L_3V_1(i) |t-t'| \ \ \ \ \forall t,t'\in [0,T],
 \end{eqnarray*}
which implies that $\psi_*(\cdot,i)$ has a finite total variance on $[0,T]$, and so  the derivative $\frac{d}{dt}\psi_*(t,i)$ exist for a.e. $t\in [0,T]$. Thus, the rest is to show (\ref{4.1}).  In fact, for any given $s',s\in [0,T]$ and $n\geq1$, by Lemma \ref{Le-3.6}, we have
\begin{eqnarray*}
\psi_n(s,i)-\psi_n(s',i)\geq -\int_{s'}^{s}\sup_{\lambda\in P(A(i))}\inf_{\mu\in P(B(i))}[r(t,i,\lambda,\mu)+\sum_{j\in S}\psi_n(t,j)q(j|t,i,\lambda,\mu)]dt-\frac{W(i)}{n},
\end{eqnarray*}
which, together with (\ref{4.3}), the dominiated convergence theorem and  and letting  $n\to\infty$, gives
\begin{eqnarray*}
\psi_*(s,i)-\psi_*(s',i)\geq -\int_{s'}^{s}\sup_{\lambda\in P(A(i))}\inf_{\mu\in P(B(i))}[r(t,i,\lambda,\mu)+\sum_{j\in S}\psi_*(t,j)q(j|t,i,\lambda,\mu)]dt.
\end{eqnarray*}
This implies that (d) is true.

(e) Let $i\in S$ and $t\in [0,T]$ be such that the derivative $\frac{d}{dt}\psi_*(t,i)$ exists and $\psi_*(t,i)<g(t,i)$.  Since $\psi_*(t,i)$ and $g(t,i)$ is continuous at $t$,  there exists  $\delta>0$ and some positive $\varepsilon$  such that
   $$\psi_*(t',i)+2\varepsilon<g(t',i) \ \ \ \ \forall t'\in (t-\delta, t+\delta),$$
which,together with (\ref{4.3}) gives that the existence of $N$ such that
 $$\psi_n(t',i)<\psi_*(t',i)+\varepsilon<g(t',i) \ \ \ \ \forall t'\in (t-\delta, t+\delta), n\geq N.$$
Thus, by Lemma \ref{Le-3.5} and (\ref{3.14}), we have
\begin{eqnarray}
 \psi_n(\hat t,i)-\psi_n(t,i)\leq -\int_{t}^{\hat t} \mathbb{H}(s,i,\psi_n(s,\cdot))ds \ \   \ \forall \hat t\in (t-\delta, t+\delta), n\geq N. \label{4.4}
 \end{eqnarray}
On the other hand, for any $n\geq 1, (s,i)\in [0,T]\times S, \lambda\in P(A(i))$, it follows from (\ref{3.14}) that there exists $\mu_n\in P(B(i))$ (also depending on the given $s,i,\lambda$) such that
\begin{eqnarray}
  \mathbb{H}(s,i,\psi_n(s,\cdot)) &\geq & \inf_{\mu\in P(B(i))}\Big\{r(s,i,\lambda,\mu)+\sum_{j\in S} \psi_n(s,j)q(j|s,i,\lambda,\mu) \Big\} \nonumber \\
                                 &=:& r(s,i,\lambda,\mu_n)+\sum_{j\in S} q(j|s,i,\lambda,\mu_n)\psi_n(s,j) \ \ \ \ \forall n\geq N, \lambda\in P(A(i)),   \label{4.5}
  \end{eqnarray}
Since $P(B(i))$ is compact, there exists a subset sequence $\{\mu_{n'}\}$ of $\{\mu_n\}$ such that $\lim_{n'\to\infty}\mu_{n'}=\mu^*\in P(B(i))$. Thus, by (\ref{4.5}) and   the  ``extended Fatou lemma" 8.3.7(b) in \cite{OL99}, we have
\begin{eqnarray*}
 \liminf_{n\to\infty}\mathbb{H}(s,i,\psi_n(s,\cdot)) &\geq & r(s,i,\lambda,\mu^*)+\sum_{j\in S} q(j|s,i,\lambda,\mu^*)\psi_*(s,j) \ \ \ \ \forall \lambda\in P(A(i)),
  \end{eqnarray*}
which, together with the arbitrariness of $\lambda\in P(A(i))$, gives
\begin{eqnarray}
 \liminf_{n\to\infty}\mathbb{H}(s,i,\psi_n(s,\cdot)) &\geq & \sup_{\lambda\in P(A(i))} \Big\{ r(s,i,\lambda,\mu^*)+\sum_{j\in S} q(j|s,i,\lambda,\mu^*)\psi_*(s,j)\Big\} \nonumber \\
                                                     &\geq & \sup_{\lambda\in P(A(i))}\inf_{\mu\in P(B(i))}\Big\{ r(s,i,\lambda,\mu)+\sum_{j\in S} q(j|s,i,\lambda,\mu)\psi_*(s,j)\Big\} \nonumber \\
                                                     &=&\mathbb{H}(s,i,\psi_*(s,\cdot)) \label{4.6}
                                                       \end{eqnarray}
Therefore, by (\ref{4.3})-(\ref{4.4}) and (\ref{4.6})  we have
\begin{eqnarray}
 \psi_*(\hat t,i)-\psi_*(t,i)\leq -\int_{t}^{\hat t} \mathbb{H}(s,i,\psi_*(s,\cdot))ds \ \   \ \forall \hat t\in (t-\delta, t+\delta),\label{4.7}
 \end{eqnarray}
Thus, since $\psi_*(\cdot,i)$ is differential at $t$,  dividing  (\ref{4.7}) with $ \hat{t}-t $ and then letting $\hat{t} \to t$, gives
 \begin{eqnarray}
	\psi_*'(t,i)\leq -\sup_{\lambda\in P(A(i))}\inf_{\mu\in P(B(i))}[r(t,i,\lambda,\mu)+\sum_{j\in S}\psi_*(t,j)q(j|t,i,\lambda,\mu)],
\end{eqnarray}
which,together with (d), gives the desirable result in (e).
\end{proof}

With the function $\psi_*$ in Theorem \ref{Th-4.1}, we introduce some notations below. Let
\begin{eqnarray}
 \tau_*:=\inf\{t| (t,x_t)\in D_*\}, \ \ \ {\rm where} \ \inf\emptyset:=+\infty,  \label{4.8}
\end{eqnarray}
with
\begin{eqnarray}
D_*:=\{(t,i) \in [0,T]\times S: \ \psi_*(t,i)=g(t,i) \} \label{4.3d}.
 \end{eqnarray}
Moreover, Lemma 4.1 in \cite{N84} gives the existence of  $(\pi^1_*,\pi^2_*)\in \Pi^1_m\times \Pi_m^2$   such that
  \begin{eqnarray}
  \mathbb{H}(t,i,\psi_*(t,\cdot))&=& \sup_{\lambda\in P(A(i))}\inf_{\mu\in P(B(i))}[r(t,i,\lambda,\mu)+\sum_{j\in S}\psi_*(t,j)q(j|t,i,\lambda,\mu)] \label{4.10} \\
              &=&\sup_{\lambda\in P(A(i))}\Big\{r(t,i,\lambda,\pi^2_*)+\sum_{j\in S} \psi_*(t,j)q(j|t,i,\lambda,\pi^2_*) \Big\} \label{4.11}  \\
              &=&\inf_{\mu\in P(B(i))}\Big\{r(t,i,\pi^1_*,\mu)+\sum_{j\in S} \psi_*(t,j)q(j|t,i,\pi^1_*,\mu) \Big\}  \ \  \forall \ t\in[0,T], i\in S. \ \ \ \ \ \ \ \ \label{4.12}
 \end{eqnarray}
To  show the existence of a Nash equilibrium, we need  the following results from

\begin{lem}\label{Le-4.1} {\rm (The extension of Dynkin's formula):  Under Assumptions \ref{As-1} and \ref{As-2}, for   $i \in S, \tau\in\Phi, (\pi^1,\pi^2)\in \Pi_1\times\Pi_2$ and $\varphi\in \mathbb{B}_{V_0,V_1}^{1}([0,T]\times S)$, we have
\begin{eqnarray*}
 && \mathbb{E}_{i}^{\pi^1,\pi^2}\left[\int_{0}^{\tau\wedge T}
\left(\varphi'(t,x_{t})+\int_{A}\int_{B}\sum_{j\in S}\varphi(t,j)q(j|t,x_t,a,b)\pi^1(da|\omega,t))\pi^2(db|\omega,t)\right)dt
\right] \\&&   \ =\mathbb{E}_{i}^{\pi^1,\pi^2}\varphi(\tau\wedge T,x_{\tau\wedge T})-\varphi(0,i),
\end{eqnarray*}
where   $\{x_t,t\geq 0\}$ may be not Markovian since  the policies  may depend on histories.

}
\end{lem}
\begin{proof} Replacing  the $T$ in Lemma 3.2 in \cite{GZ-19}  with $\tau\wedge T$ here and then following the same proof of Lemma 3.2 in \cite{GZ-19},  we see that this lemma is indeed true.
\end{proof}

\begin{thm}\label{Th-4.2} {\rm Under  Assumptions \ref{As-1},\ref{As-2} and \ref{As-3}, the following assertions hold.
\begin{description}
 \item[(a)] The value $J(i)$ of the game exists, and $J(i)=\psi_*(0,i)$ for all $ i\in S$, with $\psi_*(0,i)$ as given in Theorem \ref{Th-4.1}(a).
 \item[(b)]  The pair of strategies $(\pi^1_*;\pi^2_*,\tau_*)$ is a Nash equilibrium;
  \end{description}}
\end{thm}
\begin{proof} (a-b). Given any  $\pi^1 \in \Pi^1, s\in[0,T]$, by (\ref{4.10})-(\ref{4.11})  we have
 \begin{eqnarray*}
  \mathbb{H}(s,i,\psi_*(s,\cdot)) \geq \int_{A(i)} r(s,i,a,\pi^2_*)\pi^1(da|\omega,s)+\sum_{j\in S}\int_{A(i)} \psi_*(s,j)q(j|s,i,a,\pi^2_*)\pi^1(da|\omega,s) \     \forall i\in S,  \ \ \label{4.7a}
    \end{eqnarray*}
which,together with Theorem \ref{Th-4.1}(e) and  (\ref{4.8})-(\ref{4.10}), gives
\begin{eqnarray}
\psi_*'(s,x_s)\leq -\int_{A(x_s)} r(s,x_s,a,\pi^2_*)\pi^1(da|\omega,s)-\sum_{j\in S}\int_{A(x_s)} \psi_*(s,j)q(j|s,x_s,a,\pi^2_*)\pi^1(da|\omega,s) \ \forall s<\tau_*. \ \  \label{4.13}
\end{eqnarray}
 Thus, by (\ref{4.13}) we have
 \begin{eqnarray}
 &&\int_0^{\tau_*\wedge T} \big[\psi_*'(s,x_s)+\sum_{j\in S}\int_{A(x_s)} \psi_*(s,j)q(j|s,x_s,a,\pi^2_*)\pi^1(da|\omega,s)\Big]ds \nonumber \\
 &=&\int_{[0,\tau_*\wedge T)} \big[\psi_*'(s,x_s)+\sum_{j\in S}\int_{A(x_s)} \psi_*(s,j)q(j|s,x_s,a,\pi^2_*)\pi^1(da|\omega,s)\Big]ds  \nonumber \\
 &\leq& -\int_{[0,\tau_*\wedge T)}\int_{A(x_s)} r(s,x_s,a,\pi^2_*)\pi^1(da|\omega,s)ds \nonumber \\
 &=& -\int_0^{\tau_*\wedge T}\int_{A(x_s)} r(s,x_s,a,\pi^2_*)\pi^1(da|\omega,s)ds \label{4.14}
\end{eqnarray}
 Taking the expectation of the two sides of (\ref{4.14}), by  Lemma \ref{Le-4.1} we obtain
 \begin{eqnarray}
 \psi_*(0,i)-\mathbb{E}_{i}^{\pi^1,\pi^2_*}\psi_*(\tau_*\wedge T,x_{\tau_*\wedge T})\geq \mathbb{E}_{i}^{\pi^1,\pi^2_*}\Big[\int_{0}^{\tau_*\wedge T} \int_{A}r(s,x_s,a,\pi^2_*)\pi^2(db|\omega,s)ds\Big]. \label{4.15}
 \end{eqnarray}
 Moreover,  by Theorem \ref{Th-4.1}(c) and (\ref{4.8}), we have
 \begin{eqnarray*}
 \mathbb{E}_{i}^{\pi^1,\pi^2_*}\psi_*(\tau_*\wedge T,x_{\tau_*\wedge T})=\mathbb{E}_{i}^{\pi^1,\pi^2_*}g(\tau_*\wedge T,x_{\tau_*\wedge T}).
 \end{eqnarray*}
  This, together with   (\ref{4.15}) and (\ref{2.4}), gives
 \begin{eqnarray}
 \psi_*(0,i)&\geq& \mathbb{E}_{i}^{\pi^1,\pi^2_*}g(\tau_*\wedge T,x_{\tau_*\wedge T})+ \mathbb{E}_{i}^{\pi^1,\pi^2_*}\Big[\int_{0}^{\tau_*\wedge T} \int_{A}r(s,x_s,a,\pi^2_*)\pi^1(da|\omega,s)ds\Big] \nonumber \\
            &=&J(i,\pi^1;\pi^2_*,\tau_*), \label{4.16}
 \end{eqnarray}
  which,  together with the arbitrariness of $\pi^1\in \Pi^1$,  gives
  \begin{eqnarray}
 \psi_*(0,i)&\geq &\inf_{(\pi^2,\tau)\in\Pi^2\times \Phi} \sup_{\pi^1\in\Pi^1} J(i,\pi^1;\pi^2,\tau). \label{4.17}
 \end{eqnarray}
  On the other hand, for  $i\in S,  \pi^2\in\Pi^2, \tau \in \Phi, s\in[0,T]$, by (\ref{4.10})-(\ref{4.12})
  \begin{eqnarray*}
  \mathbb{H}(s,i,\psi_*(s,\cdot)) \leq \int_{B(i)} r(s,i,\pi^1_*,b)\pi^2(db|\omega,s)+\sum_{j\in S}\int_{B(i)} \psi_*(s,j)q(j|s,i,\pi^1_*,b)\pi^2(db|\omega,s) \     \forall i\in S,
    \end{eqnarray*}
which,together with Theorem \ref{Th-4.1}(d) and (\ref{4.10}), gives that,  for each $s\in [0,T]$ and $i\in S$,
\begin{eqnarray}
\psi_*'(s,i)\geq -\int_{B(i)} r(s,i,\pi^1_*,b)\pi^2(db|\omega,s)-\sum_{j\in S}\int_{B(i)} \psi_*(s,j)q(j|s,i,\pi^1_*,b)\pi^2(db|\omega,s). \label{4.18}
\end{eqnarray}
 Thus, by    (\ref{4.18}) and  Lemma \ref{Le-4.1}, we have
 \begin{eqnarray*}
 \psi_*(0,i)&\leq &\mathbb{E}_{i}^{\pi^1_*,\pi^2}\Big[\psi_*(\tau\wedge T,x_{\tau\wedge T})+\int_{0}^{\tau\wedge T} \int_{B}r(s,x_s,\pi^1_*,b)\pi^2(db|\omega,s)ds\Big] \nonumber\\
            &\leq &\mathbb{E}_{i}^{\pi^1_*,\pi^2}\Big[g(\tau\wedge T,x_{\tau\wedge T})+\int_{0}^{\tau\wedge T} \int_{B}r(s,x_s,\pi^1_*,b)\pi^2(db|\omega,s)ds\Big] \nonumber \\
            &=& J(i,\pi^1_*;\pi^2,\tau) \ \ \ \forall (\pi^2,\tau) \in \Pi^2\times \Phi.
 \end{eqnarray*}
 This, together with (\ref{4.16}) and (\ref{4.17}), means
 \begin{eqnarray*}
 &&\psi_*(0,i)=\sup_{\pi^1\in\Pi^1} \inf_{(\pi^2,\tau)\in\Pi^2\times \Phi} J(i,\pi^1;\pi^2,\tau)= \inf_{(\pi^2,\tau)\in\Pi^2\times \Phi}\sup_{\pi^1\in\Pi^1} J(i,\pi^1;\pi^2,\tau).\\
 && J(i,\pi^1_*;\pi^2_*,\tau_*)=\sup_{\pi^1\in\Pi^1}J(i,\pi^1;\pi^2_*,\tau_*)=\inf_{(\pi^2,\tau)\in\Pi^2\times \Phi}J(i,\pi^1_*;\pi^2,\tau)=\psi_*(0,i).
 \end{eqnarray*}
  Therefore,  $(\pi^1_*;\pi^2_*,\tau_*)$ is a Nash equilibrium, and so (b) is true.
\end{proof}

\begin{rem} \label{Re-4.1}{\rm   Obviously, Theorems \ref{Th-4.1} and \ref{Th-4.2} are the extension of Theorems 1 and 2 in \cite{A-24}, respectively,  from finite states to the general case of denumerable states and unbounded rates. }
\end{rem}

\section{An example}

\begin{exm}\label{Ex-6-1} {\rm Consider a controlled birth-death system, which has a positive birth rate $\lambda$ and a positive death rate $\mu$. Suppose that there are two controllers in this system, denoted as  player 1 and player 2, who can control the birth and death rates, respectively.  Basing on the  population size $i$ of  the system at time $t$, which is defined to be a  state of the system, player 1 can control the birth rate by taking some action $a$ from a compact subset  $A(i)$ of $[-\lambda,\lambda]$, which will result in an increased/decreasing birth rate equal to $\lambda i+a$, and which  also produce a reward rate denoted as $r_1(t,i,a)$ for player 1. On the other hand, player 2 can change the death rate by choosing some action $b$ from an compact subset  $B(i)$ of $[-\mu,\mu]$, which will result in an varying death rate given by $\mu i+b$, which also incurs a cost  at rate denoted by $c(t,i,b)$. Moreover, at any time player 2 has the option of quitting the system. If player 2 decides to quit when the state of the system is $i$ at time $t$, then he/she will pay $g(t,i)$ to player 1. Given any finite horizon $T>0$, player $1$  tries to maximize her
accumulated total rewards during the $T$-horizon, while player 2 wishes to minimize the same.}
\end{exm}
Now this system can easily be modeled via the game
model in (\ref{2.1}), where the state space is $S=\{0,1,\cdots, \}$, the action sets at state $i$ are $A(i)$ and $B(i)$. When there is not any  population (i.e., $i=0$),  it is natural to assume that $A(0)$ is  a finite subset of  $(0,\lambda]$, $B(0)=\{0\}$. Take the action spaces as  $A:=\cup_{i\in S} A(i)$ and $B:=\cup_{i\in S} B(i)$ for players 1 and 2, respectively, the transition rates are given
by
$$q(1|0,a,b) =a, \ q(0|0,a,b)=-a, \ q(j|0,a,b)=0  (j>1)  \ \ \ \forall a\in A(0), b\in B(0),$$
\begin{align}\label{Ex-1}
	&{\rm  For \ }  i\geq 1, a\in A(i), b\in B(i):  \ \ \   q(j|i,a,b) = \left\{
	\begin{array}{ll}		
\lambda i+a, &     j=i+1\\
	-\lambda i-\mu i-a-b, &    i=j   \\	
	\mu  i+b, &   j=i-1\\
0 & otherwise.
	\end{array}
	\right.
\end{align}

Naturally,   the reward function of this game  is given by $r(t,i,a,b):=r_1(t,i,a)+c(t,i,b)$ and the constraint costs  are given by $g(t,i)$.

Example \ref{Ex-6-1} highlights the importance of
the game model in this paper, and has  following facts.

\begin{con}\label{Pro-6-1} {\rm Supposed that the following conditions are satisfied:
 \begin{description}
 \item[(a)] $|r_1(t,i,a)|+|c(t,i,b)|+|g(t,i)| \leq L (i+1)$ for all $i\in S, a\in A(i),b\in B(i)$ and $ t\geq 0$, with  some constant $L>0$;
 \item[(b)] $r_1(t,i,a)$ and $c(t,i,b)$ are continuous in $(a,b)\in A(i)\times B(i)$ (for any given $i\in S,t\in [0,T]$);
 \item[(c)] $\lambda(t)$ and $\mu(t)$ are measurable in $t\in [0,T]$;
 \item[(d)] for any $i\in S$, there exists a constant $L(i)$ such that $|g(s,i)-g(t,i)|\leq L(i)|s-t|$ for all $s,t\in [0,T]$.
 \end{description}
 Then, this example has the value and a Nash equilibrium for this $T$-horizon game.}
\end{con}
\begin{proof}  Since   $A(i)$ and $B(i)$ are compact, Assumption \ref{As-3} follows from (\ref{Ex-1}) and the conditions (b,d). To verify Assumptions \ref{As-1} and \ref{As-2}, let $V_0(i)=1+i, V_1(i)=(1+i)^2$ for all $i\in S$. Then,$\forall a\in A(0)$,
\begin{eqnarray}
\sum_{j\in S} q(j|t,0,a,0)V_0(j)=a\leq  (\lambda-\mu)V_0(0)+\mu=\lambda V_0(0); \  \sum_{j\in S} q(j|t,0,a,0)V_1(j)=3a\leq 3\lambda V_1(0). \ \label{E-0}
\end{eqnarray}
Moreover,for each $i\geq 1, a\in A(i), b\in B(i)$,  by (\ref{Ex-1}) we have
\begin{eqnarray}
\sum_{j\in S} q(j|t,i,a,b)V_0(j)&=&(\mu i+b)i-(\lambda i+\mu  i+a+b)(i+1)+(\lambda +a)(i+2) \nonumber \\
                              &=& (\lambda-\mu)V_0(i)-\lambda+\mu+a-b \nonumber \\
                              &\leq& (\lambda-\mu)V_0(i)+2\mu=\lambda V_0(i) \ \ \ \ \forall  a\in A(i), b\in B(i). \label{E-1}
\end{eqnarray}
\begin{eqnarray}
\sum_{j\in S} q(j|t,i,a,b)V_1(j)&=&(\mu i+b)i^2-(\lambda i+\mu i+a+b)(i+1)^2+(\lambda i+a)(i+2)^2 \nonumber \\
                              &=& 2(\lambda i+a)i+3(\lambda i+a)-2(\mu i+b)i-(\mu i+b) \nonumber   \\
                               &\leq& (1+3\lambda) V_1(i) \ \ \ \ \forall i\geq 1, a\in A(i), b\in B(i).\label{E-2}
\end{eqnarray}
Thus,by (\ref{E-0}) and (\ref{E-1}) we see that Assumption \ref{As-1} is satisfied. Moreover,  since $q(i)\leq 2(\lambda+\mu)(i+1)$, we take $M_1$ in Assumption \ref{As-2} (b) as $1+2(\lambda+\mu)$. Then,  by (\ref{E-0}) and (\ref{E-2}) we see that Assumption \ref{As-2} holds. Thus, (a) follows from Theorem  \ref{Th-4.2}.
\end{proof}
\begin{rem} \label{Re-5.1}{\rm   Obviously, from the condition in Proposition \ref{Pro-6-1}  we see that the payoff rates in Example \ref{Ex-6-1}    are allowed to be unbounded. Therefore, the assumption of finite states and finite actions in  \cite{A-24} is not satisfied for this example here.}
\end{rem}

\section*{Acknowledgement}
This work was partly supported by the National Key Research and Development Program of China
(2022YFA1004600) and NSFC (12671381).

\section*{Data availability statement}
The authors declare that no data were used in this study. All results are derived from theoretical analysis and mathematical derivations.

\section*{Disclosure of interest}
The authors report there are no competing interests to declare.


\begin{thebibliography}{999999}

\bibitem{A-24} Averboukh1, Y. (2024). {\it   Zero-sum continuous-time Markov games with one-side stopping}. J. Oper. Res. Soci. China, {\bf 12}, 169-187.





\bibitem {BG-2014} Basu, A. and Ghosh, M.K. (2014).  {\it Zero-sum risk-sensitive stochastic games on a countable state space}. Stochastic Process. Appl., {\bf 124}, 961-983.





\bibitem {CCC-24} Cavazos-Cadena, R.; Cant$\acute{u}$-Sifuentes, Mario and Cerda-Delgado, I. (2021). {\it Nash equilibria in
a class of Markov stopping games with total reward criterion}. Mathematical Methods of Operations  Research, {\bf 94}, 319-340.


\bibitem {CR-21} Cavazos-Cadena,R.; Rodr$\acute{i}$guez-Guti$\acute{e}$rrez, L. and S$\acute{a}$nchez-Guillermo, D. (2021). {\it Markov stopping games with an absorbing state and total reward criterion}. Kybernetika, {\bf 57}, 474-492.

\bibitem {CG-23}	Chen, F. and Guo, X.P. (2023). {\it Two-person zero-sum risk-sensitive stochastic games with incomplete reward information on one side}.  Stochastic Process. Appl., {\bf 165}, 218-245.




\bibitem {De-18} De Angelis, T.; Ferrari, G. and Moriarty, J. (2018). {\it Nash equilibria of threshold type for
two-player nonzero-sum games of stopping}. Ann. Appl. Probab., {\bf  28}, 112-147.

\bibitem {Dy65}  Dynkin, E.B. (1965). {\it Game variant of a problem on optimal stopping}. Sov. Math. Dokl., {\bf 10}, 270-274.



\bibitem {GGPP23} Ghosh, M.K.; Golui, S.;Pal, C. and Pradhan, S. (2023). {\it  Discrete-time zero-sum games for Markov chains with risk-sensitive average cost criterion}. Stochastic Process. Appl., {\bf 158}, 40-74.


\bibitem {GM07} Ghosh, M.K. and Mallikarjuna Rao, K.S. (2007). {\it Zero-sum stochastic games with
stopping and control}.  Oper. Res. Lett., {\bf 35}, 799-804.


\bibitem {GPS-22} Golui, S.; Pal C.  and  Saha S. (2022).  {\it Continuous-time zero-sum games for Markov decision processes with discounted risk-sensitive cost criterion.}  Dyn. Games Appl.,  {\bf 12},  485-512.




 \bibitem {GZ-17} Guo,X. and Zhang, Y. (2017).  {\it Zero-sum continuous-time Markov pure jump game over a fixed duration}. J. Math. Anal. Appl., {\bf 452}, 1194-1208.


\bibitem  {XO05} Guo, X.P.  and Hern$\acute{\rm {a}}$ndez-Lerma, O. (2005). {\it Zero-sum continuous-time Markov games
with unbounded transition and discounted payoff rates}. Bernoulli, {\bf  11}, 1009-1029.




\bibitem{GZ-19} Guo, X.P. and Zhang, J.Y. (2019).  {\it Risk-sensitive continuous-time Markov decision processes with unbounded rates and Borel spaces}. Discrete Event Dyn. Syst., {\bf 29}, 445-471.

\bibitem{HM-14} Hamad$\acute{\rm{e}}$ne, S. and Hassani, M. (2014). {\it The multi-player nonzero-sum Dynkin game in
discrete time}. Math. Methods Oper. Res., {\bf 79}, 179-194.



\bibitem{OL99}   Hern$\acute{a}$ndez-Lerma, O. and Lasserre, J.B. (1999). {\it Further Topics on Discrete-Time Markov Control Processes}. Springer-Verlag, New York.





 \bibitem{HLG-19} Huang, X.X.; Liu, Q.L and Guo, X.P. (2019). {\it N-person nonzero-sum games for continuous-time jump processes with varying discount factors}. IEEE Trans. Automat. Control, {\bf 64},  2037-2044.

\bibitem {JN-2006} Ja\'skiewicz, A. and Nowak, A.S. {\it   Zero-sum ergodic stochastic games with Feller transition probabilities}.  SIAM J. Control Optim., 45 (2006), no. 3, 773--789.





\bibitem{Kit95} Kiefer,K.I. (1971). {\it Optimal stopped games}.  Theory Probab. Appl., {\bf 16}, 185-189.





\bibitem {LS92} Lal, A.K. and  Sinha, S. (1992). {\it Zero-sum two-person
semi-Markov games}. J. Appl. Probab., {\bf  29}, 56-72.




\bibitem {LS-05} Laraki,R. and Solan, E. (2005). {\it  The value of zero-sum stopping games in continuous
time}. SIAM J. Control Optim., {\bf 43}, 1913-1922.


\bibitem {LCM-22} L$\acute{o}$pez-Rivero,J.; Cavazos-Cadena, R. and Cruz-Su$\acute{a}$arez, H. (2022).{\it  Risk-sensitive Markov stopping games with an absorbing state}. Kybernetika, {\bf 58}, 101-122.

\bibitem {M-21} Mart$\acute{i}$nez-Cort$\acute{e}$,V. (2021). {\it Bi-personal stochastic transient Markov games with stopping times and total
reward criterion}. Kybernetika, {\bf 57},1-14.
27.

\bibitem{ML-2008} Minj\'arez-Sosa, J.A. and  Luque-V\'asquez, F. (2008).  {\it  Two person zero-sum semi-Markov games with unknown holding times distribution on one side: a discounted payoff criterion}. Appl. Math. Optim., {\bf 57},   289-305.


\bibitem {M84} Morimoto, H. (1984). {\it Dynkin games and martingale methods}.  Stochastics, {\bf  13}, 213-218.



 \bibitem {N84} Nowak, A.S. (1984). {\it On zero-sum stochastic games with general state space I.} Probab. Math. Statist., {\bf 4}, 13-32.


\bibitem {PS-20} Pal, C. and Saha, S. (2020). {\it Continuous-time zero-sum stochastic game with stopping and control}. Oper. Res. Letters, {\bf 48}, 715-719.



\bibitem{WC:2022}Wei, Q.D. and Chen, X. (2022).  {\it Discounted stochastic games for continuous-time jump processes with an uncountable state space}.  Math. Methods Oper. Res.,{\bf  95},   187-218.


\bibitem {RS-01} Rosenberg, D.; Solan, E. and Vieille, N. (2001). {\it Stopping games with randomized
strategies}, Probab. Theory Related Fields. {\bf  119},433-451.

\bibitem {SS-06}  Shmaya, E. and Solan, E. (2006). {\it Two-player nonzero-sum stopping games in discrete
time}. Ann. Probab., {\bf 32},2733-2764.

\bibitem {S-82} Stettner, L. (1982). {\it Zero-sum Markov games with stopping and impulse strategies.} Appl. Math. Optim., {\bf 9}, 1-24.

 \bibitem {TC-24} Torres-Gomar,M; Cavazos-Cadena, R. and Cruz-Su $\acute{a}$rez, H. (2024). {\it Denumerable Markov stopping
games with risk-sensitive total reward criterion}. Kybernetika-Praha, {\bf 60}, 1-18.






\end{thebibliography}
\end{document}